\documentclass[11pt,a4paper]{article}
\usepackage[T1]{fontenc}
\usepackage[utf8]{inputenc}
\usepackage{lmodern}
\usepackage[margin=30mm]{geometry}
\usepackage{amsmath,amssymb,amsthm}
\usepackage{graphicx,booktabs,tikz}
\usepackage{microtype}
\usepackage[hidelinks]{hyperref}
\usepackage{xcolor}

\DeclareMathOperator{\W}{W}

\DeclareMathOperator{\SW}{SW}
\DeclareMathOperator{\MSW}{MSW}

\DeclareMathOperator{\Lip}{Lip}
\DeclareMathOperator{\supp}{supp}

\DeclareMathOperator{\Span}{span}
\newcommand{\dd}{\mathop{}\!\mathrm{d}}

\newtheorem{theorem}{Theorem}[section]
\newtheorem{proposition}[theorem]{Proposition}
\newtheorem{lemma}[theorem]{Lemma}
\newtheorem{corollary}[theorem]{Corollary}
\theoremstyle{definition}

\theoremstyle{remark}
\newtheorem{remark}[theorem]{Remark}
\numberwithin{equation}{section}
\allowdisplaybreaks

\title{Sharp comparisons of Wasserstein distances with their sliced variants}
\author{Abdelrahman Zighem\footnote{ENS Paris, France. Contact: abdelrahman.zighem@ens.psl.eu}}
\date{\today}

\usepackage{etoolbox}
\AtBeginEnvironment{tabular}{}
\begin{document}
\maketitle
\begin{abstract}
We determine the sharp exponents for Hölder comparisons of Wasserstein distances with their sliced and max-sliced versions, for every $p \geq 1$. Our proof relies on a new multiscale inequality, which bounds Wasserstein distances by negative Besov norms.
\end{abstract}

\section{Introduction}

A coupling of two probability measures $\mu$ and $\nu$ on $\mathbb R^d$ is a probability measure on $\mathbb R^d\times\mathbb R^d$ whose marginals are $\mu$ and $\nu$. Let $\mathcal C(\mu,\nu)$ denote the set of such couplings and $\mathcal{P}_p(X)$ the set of probability measures on $X$ with finite $p$-moment. We define, for $\mu, \nu \in \mathcal{P}_p(\mathbb{R}^d)$, the Wasserstein $p$-distances as
\[
\W_p(\mu,\nu)
:=\inf_{\pi \in \mathcal{C}(\mu, \nu)}\left(\int_{\mathbb R^d \times \mathbb R^d} |x-y|^p \dd \pi(x, y)\right)^\frac{1}{p},
\]
with the usual modification when $p = \infty$. These distances take the geometry of the underlying space into account but they are expensive to compute in high dimension~\cite{peyre_cuturi}, and their empirical estimates converge at rates that deteriorate with the dimension~\cite{fournier_rate_2015, weed_sharp_2017}. This has motivated the use of sliced Wasserstein distances~\cite{rabin_wasserstein_2011,bonneel_sliced_2015} and max-sliced variations~\cite{deshpande_max-sliced_2019} in many applications. They are respectively defined as
\[
\SW_p(\mu,\nu)
:=\left(\int_{\mathbb{S}^{d-1}}\W_p(\mu^\theta,\nu^\theta)^p
\,\dd \sigma(\theta)\right)^{\frac{1}{p}} \text{ and }
\MSW_p(\mu,\nu):=\sup_{\theta\in \mathbb{S}^{d-1}}
\W_p(\mu^\theta,\nu^\theta),
\]
where $\sigma$ is the uniform distribution on the unit sphere $\mathbb{S}^{d-1} \subset \mathbb{R}^d$, and $\mu^\theta$ denotes the pushforward of $\mu$ by $x\mapsto  x\cdot \theta$. How well these substitutes compare to the true Wasserstein distance is a central question. Elementary considerations give
\[\SW_p \leq \MSW_p \leq \W_p\]
because the $L^p(\sigma)$ norm is bounded by the supremum and each projection is $1$-Lipschitz.
This leaves us searching for inequalities of the form
\[\W_p \lesssim_{d, p} R^{1 - \alpha}\SW_p^\alpha \text{ and } \W_p \lesssim_{d, p} R^{1 - \beta}\MSW_p^\beta\]
on the $d$-dimensional ball $B_R$ of radius $R$, where we wrote $f\lesssim_x g$ to denote $f\le C_x g$ for some constant $C_x \geq 0$ depending on $x$.

Let us denote by $\alpha_p$ and $\beta_p$ the suprema of valid exponents $\alpha, \beta$ in the H\"older comparisons above. In his thesis, Bonnotte~\cite[Theorem~5.1.5]{bonnotte:tel-00946781}
established the lower bound $\alpha_p \geq \frac{1}{p(d+1)}$
for all $1 \leq p < \infty$. Recent work established that $\alpha_1 = \frac{1}{d}$ and $\beta_1 = \frac{2}{d+2}$ and that both suprema are attained. In \cite{carlier2025sharpcomparisonsslicedstandard}, it is shown that the inequality $\W_1 \lesssim_d \SW_1^\frac{1}{d}$ holds and that the exponent $\frac{1}{d}$ is optimal whenever $d \geq 2$. The bound $\W_1 \lesssim_d \MSW_1^\frac{2}{d+2}$ was introduced in \cite{bobkov_quantified_2026}, and its optimality for $d \geq 2$ was later derived in \cite{niles-weed_nearly_2026}. The case $p > 1$ remained open. Our main contribution is the following Theorem~\ref{thm:sliced_comparison}. By rescaling, it suffices to consider measures supported on $B_1$.

\begin{theorem}\label{thm:sliced_comparison}
Let $d\ge2$ and define for $1 \leq p < \infty$ the optimal exponents as
\begin{align*}
    \alpha_p &= \sup \{\alpha \geq 0 \mid \exists C_{d, p} > 0, \forall \mu, \nu \in \mathcal{P}(B_1),\, \W_p(\mu, \nu) \leq C_{d, p} \SW_p(\mu, \nu)^\alpha\},\\
    \beta_p &= \sup \{\beta \geq 0 \mid \exists C_{d, p} > 0,\forall \mu, \nu \in \mathcal{P}(B_1),\, \W_p(\mu, \nu) \leq C_{d, p} \MSW_p(\mu, \nu)^\beta\}.
\end{align*}
Then
\[
\alpha_p =
\begin{cases}
\frac{p}{d+2p-2} & \text{if } 1\le p<2,\\[1.5mm]
\frac{2}{d+2} & \text{if } 2\le p<\frac{d+2}{2},\\[1.5mm]
\frac{1}{p} & \text{if } p\ge\frac{d+2}{2},
\end{cases}
\qquad
\beta_p =
\begin{cases}
\frac{2}{d+2} & \text{if } 1\le p<\frac{d+2}{2},\\[1.5mm]
\frac{1}{p} & \text{if } p\ge\frac{d+2}{2}.
\end{cases}
\]
Moreover, these suprema are attained whenever $p \neq \frac{d+2}{2}$.
\end{theorem}

In the critical case $p = \frac{d+2}{2}$, we will show that the inequality holds with an extra logarithmic factor. To prove that these exponents are optimal, we will construct families of pairs of measures achieving the matching lower bounds. More generally, our upper and lower bounds yield the optimal exponents for the general mixed-norm sliced Wasserstein distances $\SW_{q,r}$ across all $1\le p<\infty$ and $1\le q,r\le\infty$ (see Remark~\ref{rem:mixed_pqr}). 

For $d\geq 2$, the failure of bi-Lipschitz equivalence between $\W_p$ and $\SW_p$ was
established in~\cite{bayraktar_strong_2021}
for $p=1$. It was extended to all $1\leq p<\infty$ in~\cite{kitagawa_sliced_2024}, which also ruled out bi-Lipschitz equivalence 
between $\W_p$ and $\MSW_p$ in several cases. All the remaining cases for
$\W_p$ and $\MSW_p$ were recently settled in~\cite{hopper_sliced_2024}.
Our sharp Hölder comparisons recover these results and further rule out bi-Lipschitz equivalence
between $\MSW_p$ and $\SW_p$, since all the optimal exponents
are strictly smaller than one.

\begin{corollary}
    For any $1 \leq p < \infty$ and $d \geq 2$, the distances $\W_p, \SW_p$ and $\MSW_p$ are pairwise not bi-Lipschitz equivalent on $\mathcal{P}(B_1)$.
\end{corollary}

Sharp rates for the convergence of empirical measures in Wasserstein distances were obtained in~\cite{weed_sharp_2017} using dyadic grids. For $u\in\mathbb R^d$ and $j\ge0$, let $\mathcal Q_j^u:=\{u+2^{-j}(k+[0,1)^d):k\in\mathbb Z^d\}$ be the grid of cubes of side $2^{-j}$ shifted by $u$. For probability measures $\mu,\nu$ supported in $B_1$, the dyadic estimate they use is
\[
\W_p(\mu,\nu)^p\lesssim_{d,p}\sum_{j\ge0}2^{-pj}\sum_{Q\in\mathcal Q_j^u}|(\mu-\nu)(Q)|
\]
and it holds for every $p\ge1$, uniformly in $u$~\cite[Proposition~1]{weed_sharp_2017}. Their proof recursively builds a coupling which transports mass within cubes. These multiscale estimates are particularly well suited to estimating $L^p$ norms, and it is tempting to reuse their inequality directly for our problem. However, testing $\mu-\nu$ against discontinuous characteristic functions prevents the use of analytic tools such as Radon and Fourier transforms. To remove the dependence on $u$, one can consider the average over $U$ uniform on $[0,1)^d$. Since $U$ modulo $2^{-j}$ is uniform on $[0,2^{-j})^d$, we obtain
\[
\mathbb E\Bigl[\sum_{Q\in\mathcal Q_j^U}|(\mu-\nu)(Q)|\Bigr]
=2^{jd}\int_{\mathbb R^d}\bigl|(\mu-\nu)(z+[0,2^{-j})^d)\bigr|\,\dd z
=\|(\mu-\nu)*b_{2^{-j}}\|_{L^1},
\]
where $b=\mathbf 1_{(-1,0]^d}$ and $b_h(x)=h^{-d}b\left(\frac{x}{h}\right)$. Taking expectations in the dyadic estimate therefore yields
\[
\W_p(\mu,\nu)^p\lesssim_{d,p}\sum_{j\ge0}2^{-pj}\|(\mu-\nu)*b_{2^{-j}}\|_{L^1}.
\]
For general $\mu, \nu$, this convolution is still not smooth. Instead, we replace the box kernel $b$ by an arbitrary probability kernel supported in $B_1$, to obtain our main inequality:
\begin{theorem}\label{thm:multiscale}
Fix a nonnegative function $\chi\in L^1(\mathbb{R}^d)$ supported in the unit ball $B_1$ with $\int \chi = 1$, and set $\chi_h(x)=h^{-d}\chi\left(\frac{x}{h}\right)$. For probability measures $\mu,\nu$ supported in $B_1$ and $1\le p<\infty$,
\[
\W_p(\mu,\nu)^p
\le \frac{10^p}{2}\sum_{j\ge0}2^{-pj}
\| (\mu-\nu)*\chi_{2^{-j}}\|_{L^1}.
\]
In particular, the constant does not depend on the dimension $d$ or on $\chi$.
\end{theorem}

When $\chi$ is smooth, the right-hand side of Theorem~\ref{thm:multiscale} is equivalent to the negative Besov norm $\|\mu-\nu\|_{B^{-p}_{1,1}}$. This is the characterisation of Besov spaces of negative smoothness by local means \cite[Theorem~2.7]{ullrich_continuous_2012}. Precisely, for $s>0$ and $1\le q\le\infty$, one has
\[\|\eta\|_{B^{-s}_{1,q}}\asymp\left\|\left(\frac{\|\eta*\chi_{2^{-j}}\|_{L^1}}{2^{sj}}\right)_{j\ge0}\right\|_{\ell^q},\]
so that Theorem~\ref{thm:multiscale} can be read as $\W_p^p\lesssim\|\mu-\nu\|_{B^{-p}_{1,1}}$.

Comparisons with unweighted norms of negative order already exist in the literature~\cite{niles-weed_berthet_2022,peyre_comparison_2018}. However, as they bound $\W_p$, they must assume densities bounded below away from zero whenever $p > 1$, as made precise in~\cite[Theorem~9]{niles-weed_berthet_2022}. Theorem~\ref{thm:multiscale} bounds $\W_p^p$ instead, which is compatible with the obstruction and requires no density assumption at all. We expect the general procedure using Theorem~\ref{thm:multiscale} to bound $\W_p^p$ by an arbitrary discrepancy to be applicable to discrepancies other than sliced metrics.

While preparing this manuscript, we learned of concurrent work~\cite{guerin_quadratic} that establishes the inequality $\W_2 \lesssim \SW_2^\frac{2}{d+2}$ when $d \geq 3$ by a different argument, inspired by recent works on Hessian duality for optimal transport.

\subsection*{Organisation}
In Section~\ref{sec:proof_multiscale}, we prove the multiscale inequality of Theorem~\ref{thm:multiscale}. In Section~\ref{sec:wasserstein}, we derive from the inequality the bounds stated in Theorem~\ref{thm:sliced_comparison}, and establish a simple comparison between $\SW_p$ and $\MSW_p$. In Section~\ref{sec:sharpness}, we construct examples proving sharpness in all these comparisons.

\section*{Acknowledgements}

The author thanks Julien Guérin for enlightening discussions
and John Hopper for helpful feedback. The author is especially grateful to
Kimia Nadjahi and Séverin Philip for their guidance throughout this work.

\section{The multiscale inequality}\label{sec:proof_multiscale}

The coupling is built scale by scale, from the finest to the coarsest. At each step, the mass common to the two current measures is matched at a cost equal to the distance each particle has already travelled. The remaining mass of each measure is then blurred at the current scale $h$, which moves every particle by at most $h$. To keep track of these displacements, we use for finite nonnegative measures $\alpha,\beta$ of equal mass and $t\ge0$ the cost
\[
\mathcal T_t(\alpha,\beta)
:=\inf_{\gamma\in\mathcal{C}(\alpha,\beta)}
\int (|x-y|+t)^p\,\dd \gamma(x,y),
\]
where $t$ records the distance already travelled, so that $\mathcal T_0(\mu,\nu)=\W_p(\mu,\nu)^p$. Each step relies on the following lemma.

\begin{lemma}\label{lemma:one_step}
Let $\alpha,\beta$ be finite nonnegative measures of equal mass, $t\ge0$, $h>0$, and $\lambda:=\alpha\land\beta$. Then
\begin{equation}\label{eq:one_step}
\mathcal T_t(\alpha,\beta)
\le t^p\lambda(\mathbb R^d)
+\mathcal T_{t+2h}\bigl((\alpha-\lambda)*\chi_h,
                       (\beta-\lambda)*\chi_h\bigr).
\end{equation}
\end{lemma}

\begin{proof}
Couple the common mass $\lambda$ with itself along the diagonal, at cost $t^p\lambda(\mathbb R^d)$. Set $\alpha':=\alpha-\lambda$ and $\beta':=\beta-\lambda$, and disintegrate
\begin{align*}
\alpha'(\dd x)\chi_h(z-x)\,\dd z &= K_{\alpha'}(z,\dd x)\,(\alpha'*\chi_h)(\dd z), \\
\beta'(\dd y)\chi_h(w-y)\,\dd w &= K_{\beta'}(w,\dd y)\,(\beta'*\chi_h)(\dd w),
\end{align*}
where $K_{\alpha'}$ and $K_{\beta'}$ are probability kernels. Since $\chi$ is supported in $B_1$, we have $|x-z|\le h$ and $|y-w|\le h$ almost surely under these joint measures. Given $\pi\in\mathcal{C}(\alpha'*\chi_h,\beta'*\chi_h)$, let $\gamma$ be the $(x,y)$-marginal of
\[
\Gamma(\dd x,\dd y,\dd z,\dd w)
:=K_{\alpha'}(z,\dd x)\,K_{\beta'}(w,\dd y)\,\pi(\dd z,\dd w).
\]
Its first marginal is $\int K_{\alpha'}(z,\dd x)\,(\alpha'*\chi_h)(\dd z)=\alpha'(\dd x)$, and similarly its second marginal is $\beta'$, so that $\gamma\in\mathcal C(\alpha',\beta')$. Since $|x-y|+t\le |z-w|+t+2h$ holds $\Gamma$-almost surely,
\[
\int (|x-y|+t)^p\,\dd\gamma(x,y)
\le \int (|z-w|+t+2h)^p\,\dd\pi(z,w).
\]
Adding the diagonal coupling of $\lambda$ and taking the infimum over $\pi$ proves~\eqref{eq:one_step}.
\end{proof}

\begin{proof}[Proof of Theorem~\ref{thm:multiscale}]
Fix $N\ge1$ and set $h_n:=2^{-n}$. Starting from $\mu_{N+1}:=\mu$, $\nu_{N+1}:=\nu$ and $t_{N+1}:=0$, define recursively, starting from $n=N$ down to $n=0$,
\begin{align*}
\lambda_{n+1}:=\mu_{n+1}\land\nu_{n+1}, &\qquad t_n := t_{n+1}+2h_n, \\
\nu_n:=(\nu_{n+1}-\lambda_{n+1})*\chi_{h_n}, &\qquad \mu_n:=(\mu_{n+1}-\lambda_{n+1})*\chi_{h_n}.
\end{align*}
We also set $\lambda_0:=\mu_0\land\nu_0$. Note that $t_n=2\sum_{k=n}^Nh_k\le4h_n$ for $0\le n\le N$. For $0\le n\le N+1$, let $m_n:=(\mu_n-\lambda_n)(\mathbb R^d)=\frac12|\mu_n-\nu_n|(\mathbb R^d)$ be the mass left unmatched at step $n$. We use three facts:
\begin{itemize}
\item The measures $\mu_n$ and $\nu_n$ have mass $m_{n+1}$ for $0\le n\le N$, so that $\lambda_n(\mathbb R^d)\le m_{n+1}$, and $m_{N+1}\le1$.
\item Removing the common mass does not change the difference of the two measures, so that $\mu_n-\nu_n=(\mu-\nu)*\chi_{h_N}*\cdots*\chi_{h_n}$ for $0\le n\le N$. Since convolution by a probability kernel does not increase the $L^1$ norm,
\[
m_n\le\tfrac12\|(\mu-\nu)*\chi_{h_n}\|_{L^1}\qquad(0\le n\le N).
\]
\item Subtracting $\lambda_{n+1}$ does not enlarge the supports, and the convolution by $\chi_{h_n}$ enlarges them by at most $h_n$. Hence $\mu_0$ and $\nu_0$ are supported in $B_{1+\sum_nh_n}\subset B_3$.
\end{itemize}

Applying Lemma~\ref{lemma:one_step} with $t=t_{n+1}$ and $h=h_n$ for $n=N,\dots,0$, and using $t_{N+1}=0$, we obtain
\[
\W_p(\mu,\nu)^p=\mathcal T_0(\mu_{N+1},\nu_{N+1})
\le\sum_{n=1}^{N}t_n^p\,\lambda_n(\mathbb R^d)+\mathcal T_{t_0}(\mu_0,\nu_0).
\]
For the last term, we match $\lambda_0$ with itself along the diagonal, and the remainders $\mu_0-\lambda_0$, $\nu_0-\lambda_0$ arbitrarily. These remainders have mass $m_0$ and are supported in $B_3$, and $t_0\le4$, so that $\mathcal T_{t_0}(\mu_0,\nu_0)\le t_0^p\lambda_0(\mathbb R^d)+10^pm_0$. Therefore
\[
\W_p(\mu,\nu)^p\le\sum_{n=0}^{N}t_n^p\,\lambda_n(\mathbb R^d)+10^pm_0.
\]

By the properties above, $t_n^p\lambda_n(\mathbb R^d)\le4^p2^{-pn}m_{n+1}$ for $0\le n\le N$. For $n\le N-1$, the bound on $m_{n+1}$ gives
\[
4^p2^{-pn}m_{n+1}\le\frac{8^p}{2}\,2^{-p(n+1)}\|(\mu-\nu)*\chi_{2^{-(n+1)}}\|_{L^1},
\]
while for $n=N$, the bound $m_{N+1}\le1$ gives a contribution at most $4^p2^{-pN}$. Finally, $10^pm_0\le\frac{10^p}{2}\|(\mu-\nu)*\chi_1\|_{L^1}$. Since $8^p\le10^p$,
\[
\W_p(\mu,\nu)^p
\le\frac{10^p}{2}\sum_{j=0}^{N}2^{-pj}\|(\mu-\nu)*\chi_{2^{-j}}\|_{L^1}+4^p2^{-pN}.
\]
Letting $N\to\infty$ gives
\begin{equation}\label{eq:multiscale_explicit}
\W_p(\mu,\nu)^p\le\frac{10^p}{2}\sum_{j\ge0}2^{-pj}\|(\mu-\nu)*\chi_{2^{-j}}\|_{L^1},
\end{equation}
which proves Theorem~\ref{thm:multiscale}.
\end{proof}

\begin{remark}[Empirical measures]
Theorem~\ref{thm:multiscale} recovers the classical rates of convergence of empirical measures \cite{fournier_rate_2015,weed_sharp_2017}. Let $\hat\mu_n$ be the empirical measure of $n$ independent samples of a probability measure $\mu$ supported in $B_1$, and $\chi$ be bounded. Since $(\hat\mu_n-\mu)*\chi_h$ is supported in $B_2$, Cauchy--Schwarz and the independence of the samples give
\[
\mathbb E\|(\hat\mu_n-\mu)*\chi_h\|_{L^1}\le|B_2|^{\frac{1}{2}}\Bigl(\mathbb E\|(\hat\mu_n-\mu)*\chi_h\|_{L^2}^2\Bigr)^{\frac{1}{2}}\le|B_2|^{\frac{1}{2}}\frac{\|\chi_h\|_{L^2}}{\sqrt n}\lesssim(nh^d)^{-\frac{1}{2}}.
\]
Taking expectations in Theorem~\ref{thm:multiscale} gives, for $n \geq 2$,
\[
\mathbb E\,\W_p(\hat\mu_n,\mu)^p\lesssim\sum_{j\ge0}2^{-pj}\min\bigl\{1,(n2^{-jd})^{-\frac{1}{2}}\bigr\}\asymp
\begin{cases}
n^{-\frac{p}{d}}&d>2p,\\
n^{-\frac{1}{2}}\log n&d=2p,\\
n^{-\frac{1}{2}}&d<2p.
\end{cases}
\]
\end{remark}

\section{Comparisons against sliced Wasserstein distances}\label{sec:wasserstein}

Throughout this section, $d\ge2$ and $1\le p<\infty$.
\begin{remark}
  If $d = 1$ then all three distances are the same. Moreover, in all dimensions $\SW_{\infty} = \MSW_{\infty}$, and whenever $d \geq 2$ the metrics $\W_{\infty}$ and $\SW_{\infty}$ define distinct topologies, which prevents any control of $\W_\infty$ by $\SW_\infty$, since $\SW_\infty \leq \W_\infty$~\cite[Theorem~4.1]{hopper_sliced_2024}.
\end{remark}

Let us now explain how we will derive the bounds stated in Theorem~\ref{thm:sliced_comparison} from Theorem~\ref{thm:multiscale}.
\begin{lemma}\label{lemma:summation}
Let $\mu, \nu \in \mathcal{P}(B_1)$, $\chi$ as in Theorem~\ref{thm:multiscale}. Let $D \geq 0, s > 0$ and assume that an inequality of the form
\begin{equation}\label{eq:bound_local_scale}
\|(\mu-\nu)*\chi_{h}\|_{L^1} \lesssim h^{-s} D
\end{equation}
holds for all $0<h\le1$. Then we have the inequality
\begin{equation}\label{eq:general_rates}
\W_p(\mu,\nu)\lesssim
\begin{cases}
D^{\frac1s} & p<s,\\[1mm]
D^{\frac1p}\log\bigl(e+D^{-1}\bigr)^{\frac1p} & p=s,\\[1mm]
D^{\frac1p} & p>s.
\end{cases}
\end{equation}
\end{lemma}

\begin{proof}
Assume first $0<D<1$. Let $J\ge0$ be such that $2^{sJ}\le D^{-1}<2^{s(J+1)}$. Using~\eqref{eq:bound_local_scale} for $j\le J$ and the bound $\|(\mu-\nu)*\chi_h\|_{L^1}\le2$ for $j>J$ in Theorem~\ref{thm:multiscale}, we obtain
\[
 \W_p^p\lesssim D\sum_{j=0}^J2^{(s-p)j}
       +\sum_{j>J}2^{-pj}
 \lesssim D\sum_{j=0}^J2^{(s-p)j}+D^{\frac{p}{s}}.
\]
If $p<s$, the sum is comparable to its last term, so $D\cdot D^{-\frac{s-p}{s}}=D^{\frac{p}{s}}$. If $p>s$, the sum is bounded by a constant and we use $D+D^{\frac{p}{s}}\le2D$. Finally, if $p=s$ we have $D(J+1)\lesssim D\log(e+D^{-1})$. If $D\ge1$, the bound $\W_p\le2$ suffices, and if $D=0$, then $\W_p(\mu,\nu)=0$ by Theorem~\ref{thm:multiscale}. Taking $p$-th roots we obtain \eqref{eq:general_rates} as desired.
\end{proof}

\begin{remark}[Besov interpolation]\label{rem:besov_interpolation}
Assumption~\eqref{eq:bound_local_scale} only bounds the blurred difference scale by scale, while Theorem~\ref{thm:multiscale} sums the contributions of all scales. In the language of Besov spaces, the assumption is a bound on $\|\mu-\nu\|_{B^{-s}_{1,\infty}}$, uniform over scales, whereas Theorem~\ref{thm:multiscale} needs the summable quantity $\|\mu-\nu\|_{B^{-p}_{1,1}}$, which cannot be replaced by $B^{-p}_{1,q}$ for any $q>1$. For $p > s$, going from the bound at a single scale to the global bound can be interpreted as the embedding $B^{-s}_{1,\infty} \subset B^{-p}_{1,1}$. For $p < s$, this is an interpolation between the coarse bound in $B^0_{1,\infty}$ and the assumption in $B^{-s}_{1,\infty}$. Neither is available at $p = s$, as $B^{-s}_{1,\infty}\not\subset B^{-s}_{1,1}$.
\end{remark}

The conclusion of Lemma~\ref{lemma:summation}, with $D = \SW_p(\mu, \nu)$ and $s_p:=2+\frac{d-2}{\min\{p,2\}}$ as well as with $D = \MSW_p(\mu, \nu)$ and $s_*:=\frac{d+2}{2}$, gives the bounds of Theorem~\ref{thm:sliced_comparison}. It remains to show that~\eqref{eq:bound_local_scale} holds with these exponents, and this is the content of Lemma~\ref{lemma:blurred_bound}. Note that the logarithmic factor is absorbed by any exponent strictly smaller than $\frac{1}{p}$, which explains the special case $p = \frac{d+2}{2}$ in Theorem~\ref{thm:sliced_comparison}, since $p = s_* = s_p$ in that case.

We will need some standard facts about Fourier and Radon transforms, and the ridge decomposition they induce, see \cite{helgason2011integral} and the introduction of \cite{carlier2025sharpcomparisonsslicedstandard}. We use the Fourier convention $\widehat{f}(\xi) := \int_{\mathbb{R}^{d}} e^{- i x \cdot \xi} f(x) \dd x$, and denote by
\[
\mathcal R_\theta f(t):=\int_{\theta^\perp}f(t\theta+y)\dd y
\]
the Radon transform of an integrable function $f$, which satisfies the Fourier slice identity $\widehat{\mathcal R_\theta f}(r)=\widehat f(r\theta)$. Writing Fourier inversion in polar coordinates $\xi=r\theta$ ($r\in\mathbb R$, $\theta\in\mathbb S^{d-1}$), any Schwartz function $f \in \mathcal{S}(\mathbb{R}^{d})$ can be reconstructed from its ridge profiles $\psi^\theta$, $\theta\in\mathbb S^{d-1}$, through
\begin{align*}
f(x) &= \frac{1}{(2\pi)^d}\int_{\mathbb R^d} e^{ix\cdot\xi}\widehat f(\xi)\,\dd\xi
= \frac{| \mathbb{S}^{d - 1} |}{2 (2 \pi)^{d - 1}} \int_{\mathbb{S}^{d - 1}} \psi^{\theta}(x \cdot \theta)\,\dd \sigma(\theta),\\
&\qquad\text{where}\qquad \widehat{\psi^{\theta}}(r) = \lvert r\rvert^{d - 1} \widehat{f}(r \theta).
\end{align*}
These profiles are smooth, and bounded together with all their derivatives.

\begin{lemma}\label{lemma:blurred_bound}
Let $d\ge2$, $1\le p<\infty$, set $s_p:=2+\frac{d-2}{\min\{p,2\}}$ and $s_*:=\frac{d+2}{2}$, and fix a nonnegative radial probability kernel $\chi\in C^\infty(\mathbb R^d)$ with $\supp\chi\subset B_1$.
Setting $\chi_h(x)=h^{-d}\chi\left(\frac{x}{h}\right)$, for all probability measures $\mu,\nu$ supported in $B_1$ and $0<h\le1$, one has
\begin{align}
\| (\mu-\nu)*\chi_h\|_{L^1}
&\lesssim_{d,p,\chi} h^{-s_p}\bigl\|\W_1(\mu^\theta,\nu^\theta)\bigr\|_{L^p(\sigma)} \le h^{-s_p}\SW_p(\mu,\nu),
\label{eq:blurred_sw}\\
\| (\mu-\nu)*\chi_h\|_{L^1}
&\lesssim_{d,p,\chi} h^{-s_*}\MSW_1(\mu,\nu) \le h^{-s_*}\MSW_p(\mu,\nu).
\label{eq:blurred_msw}
\end{align}
\end{lemma}

\begin{proof}[Proof of Lemma~\ref{lemma:blurred_bound}]
By $L^1$ duality, Fubini and the evenness of $\chi$,
\[
\|(\mu-\nu)*\chi_h\|_{L^1}
=\sup_{\substack{|g|\le1\\ \supp g\subset B_2}}
\left|\int_{\mathbb R^d}(g*\chi_h)(x)\,\dd(\mu-\nu)(x)\right|.
\]
Fix such a function $g$, set $\psi:=g*\chi_h$, which is smooth with compact support, and write
$L_h(\theta):=\Lip(\psi^\theta)
=\|(\psi^\theta)'\|_{L^\infty(\mathbb R)}$.
For any coupling $\pi_\theta\in\mathcal C(\mu^\theta,\nu^\theta)$,
\[
\left|\int_{\mathbb R}\psi^\theta\,\dd(\mu^\theta-\nu^\theta)\right|
\le L_h(\theta)\int_{\mathbb R^2}|u-v|\,\dd\pi_\theta(u,v).
\]
Taking the infimum over couplings and using the ridge decomposition of $\psi$ therefore gives
\begin{equation}\label{eq:ridge_wp_bound}
\left|\int_{\mathbb R^d}\psi\,\dd(\mu-\nu)\right|
\lesssim
\int_{\mathbb{S}^{d-1}}L_h(\theta)
\W_1(\mu^\theta,\nu^\theta)\,\dd\sigma(\theta).
\end{equation}
We first establish the estimates
\begin{equation}\label{eq:bounds_L_h}
\|L_h\|_{L^\infty(\sigma)}\lesssim h^{-d},
\qquad
\|L_h\|_{L^2(\sigma)}\lesssim h^{-\frac{d+2}{2}},
\end{equation}
uniformly over the admissible functions $g$.
Since $\chi$ is radial, write $\upsilon(r):=\widehat\chi(re_1)$.
The Fourier formula for the ridge profiles gives
\[
\widehat{(\psi^\theta)'}(r)
=
ir|r|^{d-1}\upsilon(hr)\widehat g(r\theta).
\]
\begin{itemize}
\item \textbf{Uniform bound.}
Set
\[
m(r):=ir|r|^{d-1}\upsilon(r),
\qquad
K:=\mathcal F_{\mathbb R}^{-1}m,
\qquad
K_h(t):=h^{-d-1}K\left(\frac{t}{h}\right),
\]
where $\mathcal F_{\mathbb R}^{-1}$ denotes the inverse Fourier transform on $\mathbb R$. We first check that $K\in L^1(\mathbb R)$.
Since $\upsilon$ is Schwartz and $d\ge2$, the function $m$
is continuously differentiable with $m,m'\in L^2(\mathbb R)$.
By Cauchy--Schwarz and Plancherel,
\[
\begin{aligned}
\|K\|_{L^1(\mathbb R)}
&\le
\left(\int_{\mathbb R}\frac{\dd t}{1+t^2}\right)^{\frac{1}{2}}
\left(\int_{\mathbb R}(1+t^2)|K(t)|^2\,\dd t\right)^{\frac{1}{2}}\\
&=
\frac1{\sqrt2}
\left(
\|m\|_{L^2(\mathbb R)}^2+
\|m'\|_{L^2(\mathbb R)}^2
\right)^{\frac{1}{2}}
<\infty.
\end{aligned}
\]
By scaling, we set
\[
\widehat K_h(r)=h^{-d}m(hr)
=ir|r|^{d-1}\upsilon(hr),
\qquad
\|K_h\|_{L^1(\mathbb R)}
=h^{-d}\|K\|_{L^1(\mathbb R)}
\lesssim h^{-d}.
\]
The Fourier slice identity
$\widehat{\mathcal R_\theta g}(r)=\widehat g(r\theta)$
therefore yields
\[
(\psi^\theta)'=K_h*\mathcal R_\theta g.
\]
Since $|g|\le1$ and $\supp g\subset B_2$,
integration over hyperplane sections of $B_2$ gives
\[
\|\mathcal R_\theta g\|_{L^\infty(\mathbb R)}
\le |B_2^{d-1}|
\lesssim 1
\]
uniformly in $\theta$. Consequently, we have
\[
L_h(\theta)
=
\|(\psi^\theta)'\|_{L^\infty(\mathbb R)}
\le
\|K_h\|_{L^1(\mathbb R)}
\|\mathcal R_\theta g\|_{L^\infty(\mathbb R)}
\lesssim h^{-d}.
\]
Taking the supremum over directions proves the first bound in~\eqref{eq:bounds_L_h}.

\item \textbf{$L^2$ bound.}
Fourier inversion gives
\[
\begin{aligned}
L_h(\theta)
&=
\sup_{t\in\mathbb R}
\left|
\frac1{2\pi}
\int_{\mathbb R}
e^{irt}ir|r|^{d-1}\upsilon(hr)\widehat g(r\theta)\,\dd r
\right|\\
&\lesssim
\int_{\mathbb R}
|r|^d|\upsilon(hr)|\,|\widehat g(r\theta)|\,\dd r.
\end{aligned}
\]
By Cauchy--Schwarz,
\[
\begin{aligned}
L_h(\theta)^2
&\lesssim
\left(
\int_{\mathbb R}|r|^{d+1}|\upsilon(hr)|^2\,\dd r
\right)
\left(
\int_{\mathbb R}|r|^{d-1}|\widehat g(r\theta)|^2\,\dd r
\right)\\
&\lesssim
h^{-d-2}
\int_{\mathbb R}|r|^{d-1}|\widehat g(r\theta)|^2\,\dd r,
\end{aligned}
\]
where the last step follows from the substitution $u=hr$
and the rapid decay of $\upsilon$.

Integrating over directions, the weight $|r|^{d-1}$
is exactly the polar-coordinate Jacobian. Thus, by Plancherel, we have
\[
\begin{aligned}
\|L_h\|_{L^2(\sigma)}^2
&\lesssim
h^{-d-2}
\int_{\mathbb R^d}|\widehat g(\xi)|^2\,\dd\xi\\
&=
(2\pi)^d h^{-d-2}\|g\|_{L^2(\mathbb R^d)}^2
\lesssim h^{-d-2},
\end{aligned}
\]
since $|g|\le1$ and $\supp g\subset B_2$.
Taking the square root proves the second bound in~\eqref{eq:bounds_L_h}.
\end{itemize}

We now deduce the two smoothing bounds from
\eqref{eq:ridge_wp_bound} and~\eqref{eq:bounds_L_h}.
If $1\le p\le2$, its conjugate exponent $p'$ belongs to
$[2,\infty]$. Interpolation gives
\[
\begin{aligned}
\|L_h\|_{L^{p'}(\sigma)}
&\le
\|L_h\|_{L^\infty(\sigma)}^{1-\frac{2}{p'}}
\|L_h\|_{L^2(\sigma)}^{\frac{2}{p'}}\\
&\lesssim h^{-d+\frac{d-2}{p'}}
=h^{-2-\frac{d-2}{p}}
=h^{-s_p},
\end{aligned}
\]
with the usual interpretation when $p=1$ and $p'=\infty$.
If $1 \leq p \leq  2$, H\"older's inequality yields
\[
\int_{\mathbb{S}^{d-1}}L_h(\theta)\W_1(\mu^\theta,\nu^\theta)\,\dd\sigma(\theta)
\le \|L_h\|_{L^{p'}(\sigma)}\|\W_1(\mu^\theta,\nu^\theta)\|_{L^p(\sigma)}
\lesssim h^{-s_p}\|\W_1(\mu^\theta,\nu^\theta)\|_{L^p(\sigma)}.
\]
If $p\ge2$, Cauchy--Schwarz instead gives
\begin{align*}
&\int_{\mathbb{S}^{d-1}}L_h(\theta)\W_1(\mu^\theta,\nu^\theta)\,\dd\sigma(\theta)
\le \|L_h\|_{L^2(\sigma)}\|\W_1(\mu^\theta,\nu^\theta)\|_{L^2(\sigma)}  \\
&\le \|L_h\|_{L^2(\sigma)}\|\W_1(\mu^\theta,\nu^\theta)\|_{L^p(\sigma)}
\lesssim h^{-s_p}\|\W_1(\mu^\theta,\nu^\theta)\|_{L^p(\sigma)}.
\end{align*}
Taking the supremum over $g$ and using $\W_1\le\W_p$ proves~\eqref{eq:blurred_sw}.
Finally, for every $p\ge1$,
\begin{align*}
&\int_{\mathbb{S}^{d-1}}L_h(\theta)\W_1(\mu^\theta,\nu^\theta)\,\dd\sigma(\theta)
\le \|L_h\|_{L^1(\sigma)}\|\W_1(\mu^\theta,\nu^\theta)\|_{L^\infty(\sigma)} \\
&\le \|L_h\|_{L^2(\sigma)}\MSW_1(\mu,\nu)
\lesssim h^{-s_*}\MSW_1(\mu,\nu).
\end{align*}
Taking the supremum over $g$ proves~\eqref{eq:blurred_msw}.
\end{proof}

Note that the proof combines only two bounds on the Lipschitz constants $L_h(\theta)$ of the ridge profiles: a uniform bound, sharp for the few directions in which $g*\chi_h$ oscillates most, and an $L^2$ bound, sharp when this oscillation is spread over many directions. The sharpness constructions of Section~\ref{sec:sharpness} show that, although each bound is only sharp in its own regime, interpolating between them does not lose anything.

\begin{remark}\label{rem:direct_plancherel}
When $p\ge2$ (or for $\MSW_p$ with any $p\ge1$), the smoothing bound does not require $L^1$ duality or the ridge decomposition. Since $(\mu-\nu)*\chi_h$ is supported in $B_2$ and $t\mapsto e^{-irt}$ is $|r|$-Lipschitz, Cauchy--Schwarz and Plancherel in polar coordinates yield directly
\begin{align*}
\|(\mu-\nu)*\chi_h\|_{L^1}^2
&\le |B_2|\,\|(\mu-\nu)*\chi_h\|_{L^2}^2\\
&=\frac{|B_2|\,|\mathbb S^{d-1}|}{(2\pi)^d}\int_{\mathbb S^{d-1}}\int_0^\infty |\widehat{\mu^\theta-\nu^\theta}(r)|^2\,|\upsilon(hr)|^2\,r^{d-1}\,\dd r\,\dd\sigma(\theta)\\
&\lesssim \int_{\mathbb S^{d-1}}\W_1(\mu^\theta,\nu^\theta)^2\left(\int_0^\infty r^{d+1}|\upsilon(hr)|^2\,\dd r\right)\dd\sigma(\theta)\\
&\asymp h^{-(d+2)}\int_{\mathbb S^{d-1}}\W_1(\mu^\theta,\nu^\theta)^2\,\dd\sigma(\theta).
\end{align*}
The exponent $s_*=\frac{d+2}{2}$ can thus be interpreted as a contribution of $d$ given by the $d$-dimensional form $r^{d-1}\dd r$ and $2$ extra powers coming from $|\widehat{\mu^\theta-\nu^\theta}(r)|^2\le r^2\W_1(\mu^\theta,\nu^\theta)^2$.
\end{remark}

\begin{remark}\label{rem:mixed_pqr}
For $1\le q,r\le\infty$, define the mixed-norm sliced distance
\[
\SW_{q,r}(\mu, \nu)=\|\theta\mapsto \W_q(\mu^\theta,\nu^\theta)\|_{L^r(\sigma)},
\]
so that $\SW_p=\SW_{p,p}$ and $\MSW_p=\SW_{p,\infty}$. These distances are studied in more depth in \cite{kitagawa_sliced_2024}. Because Lemma~\ref{lemma:blurred_bound} only ever uses $\W_1(\mu^\theta,\nu^\theta)$ on each slice, while every sharpness construction in Section~\ref{sec:sharpness} controls $\W_\infty(\mu^\theta,\nu^\theta)$ on each slice, the proof establishes the exact optimal exponent in $\W_p\lesssim \SW_{q,r}^{\alpha(p,q,r)}$ for every triple $(p,q,r)\in[1,\infty)\times[1,\infty]^2$:
\[
\alpha(p,q,r)= \min\left\{\frac{1}{p},\frac{1}{s_r}\right\},
\]
attained whenever $p\neq s_r:=2+\frac{d-2}{\min\{r,2\}}$ (and holding with a logarithmic factor when $p=s_r$). In particular, the 1D transport order $q$ has no effect on the optimal exponent.
\end{remark}

We conclude this section with a direct comparison between the sliced distances, whose optimality is given by Corollary~\ref{cor:sharp_exponents}(i).

\begin{proposition}\label{prop:msw_sw}
Let $d\ge2$ and $1\le p<\infty$. For all probability measures $\mu,\nu$ supported in $B_1$,
\[
    \MSW_p(\mu,\nu) \lesssim_{d,p} \SW_p(\mu,\nu)^{\frac{p}{p + d - 1}}.
\]
\end{proposition}

\begin{proof}
    First, we show that $f(\theta) = \W_p(\mu^\theta,\nu^\theta)$ is
$2$-Lipschitz. For any probability measure $\mu$ supported in $B_1$,
the coupling $(\theta \cdot X,\phi \cdot X)$, where $X \sim \mu$, gives $\W_p(\mu^\theta,\mu^\phi) \le |\theta-\phi|$. The triangle inequality therefore yields
\[
f(\theta)
\le \W_p(\mu^\theta,\mu^\phi)
   + f(\phi)
   + \W_p(\nu^\phi,\nu^\theta)
\le f(\phi) + 2|\theta-\phi|.
\]
Swapping $\theta$ and $\phi$, we obtain
$|f(\theta)-f(\phi)| \le 2|\theta-\phi|$.
This regularity is studied in more detail in
\cite[Lemma~1]{nietert2022statisticalrobustnesscomputationalguarantees}.
Now let $f_* := \max f$. If $f_*=0$, the conclusion is immediate.
Otherwise, choose $\theta_*$ such that $f(\theta_*)=f_*$ and define $\Theta := \left\{\theta \in \mathbb{S}^{d-1} \mid
|\theta-\theta_*| \le \frac{f_*}{4}\right\}$. By Lipschitz continuity, $f(\theta) \ge \frac{f_*}{2}$ on $\Theta$, and since $f_* \le 2$, one has $\sigma(\Theta) \asymp f_*^{d-1}$. Consequently,
\[
\SW_p^p
= \int_{\mathbb{S}^{d-1}} f(\theta)^p\,\dd \sigma(\theta)
\ge \left(\frac{f_*}{2}\right)^p \sigma(\Theta)
\gtrsim f_*^{p+d-1}.
\]
Rearranging gives the desired inequality.
\end{proof}

\section{Sharpness constructions}\label{sec:sharpness}

All the optimality statements of this paper are proved in the same way: for each comparison $A\lesssim D^\kappa$, we exhibit pairs of probability measures $\mu_\varepsilon,\nu_\varepsilon$ supported in a fixed ball $B_R$, rescaled to $B_1$ without changing exponents, such that $A(\mu_\varepsilon,\nu_\varepsilon)\gtrsim\varepsilon^\alpha$ and $D(\mu_\varepsilon,\nu_\varepsilon)\lesssim\varepsilon^\beta$, enforcing $\kappa\le\frac{\alpha}{\beta}$ as $\varepsilon\to0$. We use two elementary constructions reflecting two distinct mechanisms:
\begin{itemize}
\item Oscillations (Subsection~\ref{sec:wavefronts}), which transport mass of order $1$ over distance $\varepsilon$. Three distinct choices of phase simultaneously yield the sharpness of $\MSW_p\lesssim\SW_p^{\frac{p}{p+d-1}}$, of $\W_p\lesssim\SW_p^{\frac{p}{2p+d-2}}$ ($1\le p\le2$), and of $\W_p\lesssim\MSW_p^{\frac{2}{d+2}}$ ($1 \leq p \leq \frac{d+2}{2}$) as well as $\W_p\lesssim\SW_p^{\frac{2}{d+2}}$ ($2 \leq p \leq \frac{d+2}{2}$). The last inequalities are to be read with the appropriate extra logarithmic factor when $p = \frac{d+2}{2}$.
\item Atomic mass (Subsection~\ref{sec:circle_atom}), which transports mass $\varepsilon$ over distance of order $1$ while hiding the atom inside the positive density of every 1D projection, yields the optimality of the exponent $\frac{1}{p}$ when $\frac{d+2}{2} \leq p$.
\end{itemize}

The phase transition at $p=\frac{d+2}{2}$ in Theorem~\ref{thm:sliced_comparison} is the crossing point between the two competing regimes: oscillation (mass $1$, distance $\varepsilon$) dominates for $p<\frac{d+2}{2}$, while small mass displacement (mass $\varepsilon$, distance $1$) dominates for $p>\frac{d+2}{2}$. Both constructions convert a 1D CDF difference domination into a bound on $\W_\infty$ through the following elementary lemma.

\begin{lemma}\label{lemma:winf_background}
Let $\mu,\nu$ be compactly supported probability measures on $\mathbb{R}$, write $H := F_{\mu} - F_{\nu}$, and suppose both measures dominate $b(t)\,\dd t$, with $b \ge 0$. If $|H| \le v\,b$ almost everywhere for some $v\ge0$, then $\W_{\infty}(\mu,\nu) \le v$.
\end{lemma}

\begin{proof}
If $v=0$, then $H=0$ almost everywhere, hence everywhere by right-continuity, and $\mu=\nu$. Assume $v>0$. Since $\W_{\infty}(\mu,\nu) = \|F_{\mu}^{-1} - F_{\nu}^{-1}\|_{L^{\infty}((0,1))}$, it suffices to check that
\[
F_{\nu}(t)\le F_{\mu}(t+v)
\qquad\text{and}\qquad
F_{\mu}(t)\le F_{\nu}(t+v)
\qquad\text{for all } t\in\mathbb R,
\]
as these give $F_\mu^{-1}\le F_\nu^{-1}+v$ and $F_\nu^{-1}\le F_\mu^{-1}+v$. By symmetry, we only prove the first inequality. Both measures dominate $b(t)\,\dd t$, so $F_\mu(\beta)-F_\mu(\alpha)\ge\int_\alpha^\beta b(s)\,\dd s$ and $F_\nu(\beta)-F_\nu(\alpha)\ge\int_\alpha^\beta b(s)\,\dd s$ for all $\alpha\le\beta$. Fix $t\in\mathbb R$ and set $\mathcal I:=\int_t^{t+v}b(s)\,\dd s$. For almost every $s\in[t,t+v]$,
\[
F_{\mu}(t+v)-F_{\nu}(t)
=\bigl[F_{\mu}(t+v)-F_{\mu}(s)\bigr]+H(s)+\bigl[F_{\nu}(s)-F_{\nu}(t)\bigr]
\ge \mathcal I+H(s)\ge \mathcal I-v\,b(s).
\]
Averaging over $s\in[t,t+v]$ yields $F_{\mu}(t+v)-F_{\nu}(t)\ge \mathcal I-\frac1v\int_t^{t+v}v\,b(s)\,\dd s=0$.
\end{proof}

\subsection{Oscillations}\label{sec:wavefronts}

\begin{figure}[htbp]
\centering
\begin{tikzpicture}[font=\small,front/.style={draw=teal!75!black,semithick}]
\foreach \col/\phase in {0/{\Psi_{\rm flat}},1/{\Psi_0},2/{\Psi_1}} {
  \begin{scope}[xshift=\col*3.35cm]
    \node at (0,1.30) {$\phase$};
    \begin{scope}[x=5cm,y=3.5cm,shift={(-.75,0)}]
      \path[fill=black!5,draw=black!45] (.5,-.125)--(1,-.25)--(1,.25)--(.5,.125)--cycle;
      \clip (.5,-.125)--(1,-.25)--(1,.25)--(.5,.125)--cycle;
      \foreach \k in {-4,...,4} {
        \ifnum\col=0
          \draw[front] (.5,{.06*\k})--(1,{.06*\k});
        \else
          \draw[front] (.5,{.5*.06*\k})--(1,{.06*\k});
        \fi
      }
    \end{scope}
    \begin{scope}[yshift=-2.05cm,x=6.67cm,y=5cm]
      \path[fill=black!5,draw=black!45] (-.1875,-.1875) rectangle (.1875,.1875);
      \clip (-.1875,-.1875) rectangle (.1875,.1875);
      \foreach \k in {-4,...,4} {
        \ifcase\col
          \draw[front] (-.1875,{.06*\k})--(.1875,{.06*\k});
        \or
          \draw[front] (-.1875,{.045*\k})--(.1875,{.045*\k});
        \or
          \draw[front] plot[domain=-.1875:.1875,samples=35] (\x,{.045*\k+\x*\x/1.5});
        \fi
      }
    \end{scope}
  \end{scope}
}
\node[anchor=east,align=right] at (-1.43,0) {$x_2=0$\\[-1pt]$\scriptstyle (x_1,x_3)$};
\node[anchor=east,align=right] at (-1.43,-2.05) {$x_1=\frac{3}{4}$\\[-1pt]$\scriptstyle (x_2,x_3)$};
\end{tikzpicture}
\caption{Equally spaced phase levels inside $K$ in dimension three.} 
\label{fig:sharpness_fronts}
\end{figure}
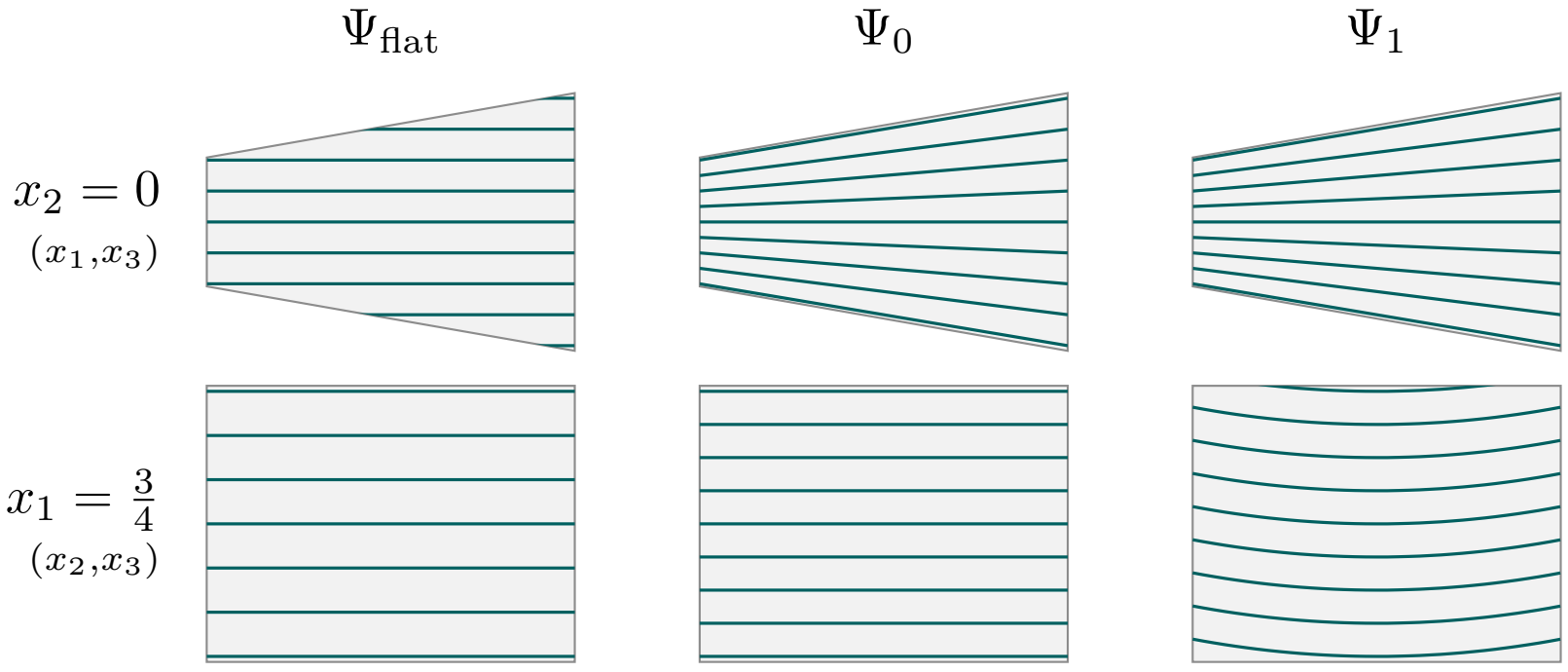

Write $x=(x_1,x',x_d)\in\mathbb R\times\mathbb R^{d-2}\times\mathbb R$ (omitting $x'$ when $d=2$). Fix three nonzero nonnegative smooth bump functions
\[
\varphi\in C_c^\infty\left(\left(\tfrac12,1\right)\right),
\qquad
\psi\in C_c^\infty\left(B_{\frac{1}{4}}^{d-2}\right),
\qquad
\chi\in C_c^\infty\left(\left(-\tfrac14,\tfrac14\right)\right)
\]
(omitting $\psi$ when $d=2$), and set
\[
A(x):=\varphi(x_1)\,\psi\!\left(\frac{x'}{x_1}\right)\chi\!\left(\frac{x_d}{x_1}\right).
\]
Its support is contained in $K:=\{x\in\mathbb R^d : x_1\in[\frac12,1],\, |x'|\le\frac{x_1}{4},\, |x_d|\le\frac{x_1}{4}\}$, and every $x\in K$ satisfies $|x|^2\le 1+\frac1{16}+\frac1{16}<\frac94$, so $K\subset B_{\frac{3}{2}}$. We consider three smooth phases on $K$:
\[
\Psi_{\mathrm{flat}}(x):=x_d,
\qquad
\Psi_0(x):=\frac{x_d}{x_1},
\qquad
\Psi_1(x):=\frac{x_d}{x_1}-\frac{|x'|^2}{2x_1^2}
\]
(with $\Psi_1=\Psi_0$ when $d=2$). For a chosen phase $\Psi\in\{\Psi_{\mathrm{flat}},\Psi_0,\Psi_1\}$ and $0<\varepsilon\le 1$, define
\begin{align*}
g_\varepsilon(x)&:=c\varepsilon\,A(x)\sin\!\left(\frac{\Psi(x)}{\varepsilon}\right),\\
f_\varepsilon(x)&:=\partial_{x_d}g_\varepsilon(x)
=c\,(\partial_{x_d}\Psi)\,A\cos\!\left(\frac{\Psi}{\varepsilon}\right)
 +c\varepsilon\,(\partial_{x_d}A)\sin\!\left(\frac{\Psi}{\varepsilon}\right).
\end{align*}
Figure~\ref{fig:sharpness_fronts} illustrates how the choice of phase affects cancellation of the oscillations under projection. With $\Psi_{\rm flat}$, all fronts are parallel, so projection onto their normal exactly preserves the oscillation. For $\Psi_0$, the fronts are fanned out in the longitudinal section, so a slicing hyperplane can align with only one front at a time, and approximately align with only a small portion of those. The transverse curvature of $\Psi_1$ makes this alignment local, producing further cancellation even in the most aligned direction.

Writing the density $f_\varepsilon$ as the derivative of $g_\varepsilon$ will allow us to control integrals against $f_\varepsilon$, for instance by applying the divergence theorem (Step 2 below). Notice that $\supp f_\varepsilon\subset K\subset B_{\frac{3}{2}}$, $\int_{\mathbb R^d}f_\varepsilon=0$, and $\|f_\varepsilon\|_{L^\infty}\lesssim c$ uniformly in $\varepsilon\in(0,1]$. Fix $c>0$ small enough (depending only on $d,\varphi,\psi,\chi$) so that $\|f_\varepsilon\|_{L^\infty}\le |B_2|^{-1}$.

Let $\rho(x):=|B_2|^{-1}\mathbf 1_{B_2}(x)$ be the uniform probability density on $B_2$, and let $\Lambda_\varepsilon$ be the truncated $d$-dimensional Cauchy probability measure
\[
\dd\Lambda_\varepsilon(x)
:=c_\varepsilon\frac{\varepsilon}{(\varepsilon^2+|x|^2)^{\frac{d+1}{2}}}\mathbf 1_{|x|<10}\,\dd x.
\]
The substitution $x=\varepsilon y$ shows that the normalising constant satisfies $c_\varepsilon\asymp 1$. Explicitly, by radial symmetry the density $\ell_\varepsilon$ of $\Lambda_\varepsilon^\theta$ is independent of $\theta$, and for $|t|\le\frac32$, writing $\varsigma:=\varepsilon^2+t^2$ and restricting the hyperplane integral over $y\in\theta^\perp$ to $\{|y|\le\sqrt\varsigma\}\subset\{|y|^2<100-t^2\}$,
\begin{equation}\label{eq:cauchy_proj}
\ell_\varepsilon(t)
=c_\varepsilon\int_{|y|^2<100-t^2}\frac{\varepsilon}{(\varsigma+|y|^2)^{\frac{d+1}{2}}}\,\dd y
\ge c_\varepsilon\int_{|y|\le\sqrt\varsigma}\frac{\varepsilon}{(2\varsigma)^{\frac{d+1}{2}}}\,\dd y
\gtrsim \frac{\varepsilon}{\varepsilon^2+t^2}.
\end{equation}
We set $b_\varepsilon(t):=\frac12\ell_\varepsilon(t)$ and define the probability measures supported in $B_{10}$:
\[
\mu_\varepsilon:=\frac12\Lambda_\varepsilon+\frac12(\rho+f_\varepsilon)\,\dd x,
\qquad
\nu_\varepsilon:=\frac12\Lambda_\varepsilon+\frac12\rho\,\dd x.
\]

The background noise $\dd\Lambda_\varepsilon(x)$ added to both measures ensures that each projected measure dominates $b_\varepsilon(t) \dd t$, as needed to apply Lemma~\ref{lemma:winf_background}.

\begin{proposition}\label{prop:wavefront_bounds}
For $\varepsilon>0$ small enough and every fixed $1\le p<\infty$:
\begin{enumerate}
\item[(i)] With $\Psi=\Psi_{\mathrm{flat}}$, one has $\MSW_1(\mu_\varepsilon,\nu_\varepsilon)\gtrsim\varepsilon$ and $\|\W_\infty(\mu_\varepsilon^\theta,\nu_\varepsilon^\theta)\|_{L^p(\sigma)}\lesssim\varepsilon^{1+\frac{d-1}{p}}$.
\item[(ii)] With $\Psi=\Psi_0$, one has $\W_1(\mu_\varepsilon,\nu_\varepsilon)\gtrsim\varepsilon$ and $\|\W_\infty(\mu_\varepsilon^\theta,\nu_\varepsilon^\theta)\|_{L^p(\sigma)}\lesssim\varepsilon^{2+\frac{d-2}{p}}$.
\item[(iii)] With $\Psi=\Psi_1$, one has $\W_1(\mu_\varepsilon,\nu_\varepsilon)\gtrsim\varepsilon$ and $\MSW_\infty(\mu_\varepsilon,\nu_\varepsilon)\lesssim\varepsilon^{\frac{d+2}{2}}$.
\end{enumerate}
\end{proposition}

Before proving Proposition~\ref{prop:wavefront_bounds}, we record its immediate optimality consequences (using $\W_p\ge\W_1$, $\MSW_p\ge\MSW_1$, and $\SW_p\le\|\W_\infty(\mu^\theta,\nu^\theta)\|_{L^p(\sigma)}\le\MSW_\infty$).

\begin{corollary}\label{cor:sharp_exponents}
Let $d\ge2$, $1\le p<\infty$ and $\kappa>0$, and suppose one of the following bounds holds for all $\mu,\nu\in\mathcal P(B_1)$:
\begin{enumerate}
\item[(i)] If $\MSW_p(\mu,\nu)\lesssim\SW_p(\mu,\nu)^\kappa$, then $\kappa\le\frac{p}{p+d-1}$.
\item[(ii)] If $\W_p(\mu,\nu)\lesssim\SW_p(\mu,\nu)^\kappa$, then $\kappa\le\min\bigl\{\frac{p}{2p+d-2},\,\frac{2}{d+2}\bigr\}$.
\item[(iii)] If $\W_p(\mu,\nu)\lesssim\MSW_p(\mu,\nu)^\kappa$, then $\kappa\le\frac{2}{d+2}$.
\end{enumerate}
\end{corollary}

\begin{proof}
Rescaling $(\mu_\varepsilon,\nu_\varepsilon)$ from $B_{10}$ to $B_1$ and letting $\varepsilon\to0$, parts (i), (ii)+(iii), and (iii) of Proposition~\ref{prop:wavefront_bounds} immediately yield (i), (ii), and (iii) respectively.
\end{proof}

We note that the same bounds hold with $\SW_p$ replaced by $\SW_{q,p}$ and $\MSW_p$ replaced by $\SW_{q,\infty}$ for any $1\le q\le\infty$ (see Remark~\ref{rem:mixed_pqr}). The proof of Proposition~\ref{prop:wavefront_bounds} uses the following integration by parts estimate several times.

\begin{lemma}[Fourier decay]\label{lemma:fourier_decay}
For every integer $N\ge1$ and $a\in C_c^N(\mathbb R^m)$,
\[
 |\widehat a(\xi)|\lesssim_{m,N}(1+|\xi|)^{-N}
 \sum_{|\alpha|\le N}\|\partial^\alpha a\|_{L^1}.
\]
\end{lemma}
\begin{proof}
For $|\xi|\le1$, use $|\widehat a(\xi)|\le\|a\|_{L^1}$. For $|\xi|>1$, set $v=\frac{\xi}{|\xi|}$. Since $\partial_v e^{-ix\cdot\xi}=-i|\xi|e^{-ix\cdot\xi}$, integrating by parts $N$ times gives $|\widehat a(\xi)|\le |\xi|^{-N}\|\partial_v^N a\|_{L^1}$. Expanding $\partial_v^N$ in coordinate derivatives yields the claim.
\end{proof}

\begin{proof}[Proof of Proposition~\ref{prop:wavefront_bounds}]
We establish the lower bounds first, then the upper bounds on the projected CDF differences.

\medskip\noindent\textbf{Step 1: Lower bounds.}
We obtain a lower bound by Kantorovich duality. For $\Psi\in\{\Psi_0,\Psi_1\}$, set $\phi_\varepsilon(x):=\varepsilon\,A(x)\cos\left(\frac{\Psi(x)}{\varepsilon}\right)$. On $K$, $|\nabla\phi_\varepsilon|\le\varepsilon|\nabla A|+|A|\,|\nabla\Psi|\lesssim 1$, so $\Lip(\phi_\varepsilon)\lesssim 1$. Using $\cos^2\left(\frac{\Psi}{\varepsilon}\right)=\frac12+\frac12\cos\left(\frac{2\Psi}{\varepsilon}\right)$ and $(\partial_{x_d}\Psi)\cos\left(\frac{2\Psi}{\varepsilon}\right)=\frac\varepsilon2\partial_{x_d}\sin\left(\frac{2\Psi}{\varepsilon}\right)$, we obtain
\begin{align*}
\int_{\mathbb R^d}\phi_\varepsilon\,\dd(\mu_\varepsilon-\nu_\varepsilon)
&=\frac{c\varepsilon}{2}\int_{\mathbb R^d}(\partial_{x_d}\Psi)A^2\cos^2\!\left(\frac{\Psi}{\varepsilon}\right)\dd x+O(\varepsilon^2)\\
&=\frac{c\varepsilon}{4}\int_{\mathbb R^d}(\partial_{x_d}\Psi)A^2\,\dd x+O(\varepsilon^2)
\gtrsim\varepsilon,
\end{align*}
since $\partial_{x_d}\Psi=\frac{1}{x_1}\ge1$ on $K$. By Kantorovich duality, $\W_1(\mu_\varepsilon,\nu_\varepsilon)\gtrsim\varepsilon$. For $\Psi=\Psi_{\mathrm{flat}}$, testing $\mu_\varepsilon^{e_d}-\nu_\varepsilon^{e_d}$ against the $1$-Lipschitz function $t\mapsto\varepsilon\cos\left(\frac{t}{\varepsilon}\right)$ results in a similar computation, leading to $\MSW_1(\mu_\varepsilon,\nu_\varepsilon)\ge\W_1(\mu_\varepsilon^{e_d},\nu_\varepsilon^{e_d})\gtrsim\varepsilon$.

\medskip\noindent\textbf{Step 2: Computing the projected CDF difference.}
Fix $\theta=(\theta_1,\theta',\theta_d)\in\mathbb S^{d-1}$ and write $H_\varepsilon^\theta:=F_{\mu_\varepsilon^\theta}-F_{\nu_\varepsilon^\theta}$. Since $\supp f_\varepsilon\subset B_{\frac{3}{2}}$ and $\int f_\varepsilon=0$, we have $H_\varepsilon^\theta(t)=0$ for $|t|>\frac32$. For $|t|\le\frac32$, applying the divergence theorem to $g_\varepsilon e_d$ on the half-space $\{x\cdot\theta\le t\}$ (with outward unit normal $\theta$) gives
\begin{align} 
H_\varepsilon^\theta(t)
&=\frac12\int_{x\cdot\theta\le t}\partial_{x_d}g_\varepsilon(x)\,\dd x 
\nonumber=\frac{\theta_d}{2}\int_{x\cdot\theta=t}g_\varepsilon(x)\,\dd\mathcal H^{d-1}(x) \\
&=\frac{c\varepsilon\theta_d}{2}\operatorname{Im}\int_{x\cdot\theta=t}A(x)\,e^{i\frac{\Psi(x)}{\varepsilon}}\,\dd\mathcal H^{d-1}(x), \label{eq:cdf_diff}
\end{align}
where $\mathcal{H}^{d-1}$ is the $(d-1)$-dimensional Hausdorff measure on the hyperplane $\{x \cdot \theta = t\}$.

For $|t|\le \frac{3}{2}$, the common uniform density on $B_2\setminus B_{\frac{3}{2}}$ contributes at least $a_d>0$ to each projected density, since every such slice of the shell has area bounded below uniformly in $t$ and $\theta$. The common Cauchy component contributes $b_\varepsilon(t)$. Since $H_\varepsilon^\theta$ vanishes outside this interval, Lemma~\ref{lemma:winf_background} gives
\begin{equation}\label{eq:projected_background}
\W_\infty(\mu_\varepsilon^\theta,\nu_\varepsilon^\theta)
\le \sup_{|t|\le \frac{3}{2}}\frac{|H_\varepsilon^\theta(t)|}{a_d+b_\varepsilon(t)}.
\end{equation}

\medskip\noindent\textbf{Step 3: Transverse directions ($|\theta_d|\le\frac14$).}
Set $v=\frac{e_d-\theta_d\theta}{\sqrt{1-\theta_d^2}}$ to be the normalised projection of $e_d$ onto $\theta^\perp$, tangent to the hyperplane $\{x \cdot \theta = t\}$. Given an orthogonal decomposition $x=z+rv$ with $z\cdot\theta=t$ and $z\cdot v=0$, the change of variable $s=\Psi(z+rv)$ in the following line integral gives
\[
\int A(z+rv)e^{i\frac{\Psi(z+rv)}{\varepsilon}}\,\dd r
=\int a_z(s)e^{i\frac{s}{\varepsilon}}\,\dd s,
\qquad
a_z(s)=\frac{A(z+r(s)v)}{\partial_v\Psi(z+r(s)v)}.
\]
Up to extension by $0$ outside of $K$, the functions $a_z$ have common compact support and uniformly bounded derivatives, since $\partial_v\Psi\ge\frac12$ on $K$. Lemma~\ref{lemma:fourier_decay} thus bounds the integral by $O(\varepsilon^{d+2})$, uniformly in $z,\theta,t$. Integrating the variable $z$ over $E_t=\{z:z\cdot\theta=t,\ z\cdot v=0\}$ recovers the integral expression in \eqref{eq:cdf_diff}, giving $|H_\varepsilon^\theta(t)|\lesssim\varepsilon^{d+3}$. Thus~\eqref{eq:projected_background} gives
\[
\W_\infty(\mu_\varepsilon^\theta,\nu_\varepsilon^\theta)\lesssim\varepsilon^{d+3}
\qquad\text{whenever }|\theta_d|\le\frac14.
\]

\medskip\noindent\textbf{Step 4: Remaining directions ($|\theta_d|>\frac14$).}
Write $\tilde\theta=(\theta_1,\theta')$ and parametrise $\{x\cdot\theta=t\}$ by $\Phi_t(y)=\left(y,\frac{t-\tilde\theta\cdot y}{\theta_d}\right)$. The surface element is $|\theta_d|^{-1}\dd y$, so~\eqref{eq:cdf_diff} gives
\[
|H_\varepsilon^\theta(t)|\lesssim\varepsilon\left|\int_{\mathbb R^{d-1}} A_t(y)e^{i\frac{\Psi(\Phi_t(y))}{\varepsilon}}\,\dd y\right|,
\qquad A_t=A\circ\Phi_t.
\]
The functions $A_t$ have common compact support and uniformly bounded derivatives since $|\theta_d|>\frac{1}{4}$.

\emph{Flat phase.}
The integral in $y$ equals $e^{i\frac{t}{\varepsilon\theta_d}}\widehat A_t\left(\frac{\tilde\theta}{\varepsilon\theta_d}\right)$. An application of Lemma~\ref{lemma:fourier_decay} yields $|H_\varepsilon^\theta(t)|\lesssim \varepsilon\left(1+\frac{|\tilde\theta|}{\varepsilon}\right)^{-d}$.

\emph{Phases $\Psi_0$ and $\Psi_1$.}
For $y=(x_1,x')$, we set coordinates $s=\frac{1}{x_1}$ and $u=\frac{x'}{x_1}$, so that the expression for the two phases decouples to
\[
\Psi_\gamma(\Phi_t(y))=\frac{ts-\theta_1-\theta'\cdot u}{\theta_d}-\frac\gamma2|u|^2,
\qquad \gamma\in\{0,1\}.
\]
Since $\dd y=s^{-d}\dd s\,\dd u$, integrating first in $s$ gives
\[
|H_\varepsilon^\theta(t)|\lesssim\varepsilon\left|\int h(u)e^{-\frac{i}{\varepsilon}\left(\frac{\theta'\cdot u}{\theta_d}+\frac{\gamma|u|^2}{2}\right)}\,\dd u\right|,
\qquad
h(u)=\int_1^2 s^{-d}A_t\left(\frac{(1,u)}{s}\right)e^{i\frac{ts}{\varepsilon\theta_d}}\,\dd s.
\]
The amplitude in $h$ is smooth and supported in $[1,2]\times B_{\frac{1}{4}}^{d-2}$ with uniformly bounded derivatives. Applying Lemma~\ref{lemma:fourier_decay} in $s$ gives, for every multi-index $\alpha$,
\[
\|\partial_u^\alpha h\|_\infty\lesssim_\alpha \left(1+\frac{|t|}{\varepsilon}\right)^{-2}
\asymp \frac{\varepsilon^2}{\varepsilon^2+t^2}.
\]
Suppose $m:=d-2>0$. For $\gamma=0$, Lemma~\ref{lemma:fourier_decay} further gives
\begin{align*}
\left|\int h(u)e^{-i\frac{u\cdot\theta'}{\varepsilon\theta_d}}\,\dd u\right|
=|\widehat h\left(\tfrac{\theta'}{\varepsilon\theta_d}\right)|
\lesssim \left(1+\frac{|\theta'|}{\varepsilon}\right)^{-d}
\sum_{|\alpha|\le d}\|\partial^\alpha h\|_{L^1}
\lesssim \left(1+\frac{|\theta'|}{\varepsilon}\right)^{-d}\frac{\varepsilon^2}{\varepsilon^2+t^2}.
\end{align*}

For $\gamma=1$, set $k_\varepsilon(u)=e^{-i\frac{|u|^2}{2\varepsilon}}$. Its Fourier transform has constant modulus $(2\pi\varepsilon)^{\frac{m}{2}}$, so
\begin{align*}
\left|\int h(u)k_\varepsilon(u)e^{-i\frac{u\cdot\theta'}{\varepsilon\theta_d}}\,\dd u\right|
&=\frac{1}{(2\pi)^m}\left|\int \widehat h(\eta)\widehat k_\varepsilon\left(\tfrac{\theta'}{\varepsilon\theta_d}-\eta\right)\,\dd\eta\right|\\
&\le \frac{\|\widehat k_\varepsilon\|_\infty}{(2\pi)^m}\int |\widehat h(\eta)|\,\dd\eta
\lesssim \varepsilon^{\frac{m}{2}}\frac{\varepsilon^2}{\varepsilon^2+t^2}.
\end{align*}
Indeed, Lemma~\ref{lemma:fourier_decay} with $N=m+1$ and the same derivative bounds gives $\|\hat{h}\|_1 \lesssim \frac{\varepsilon^2}{\varepsilon^2 + t^2}$.

Applying~\eqref{eq:projected_background} and using $b_\varepsilon(t)\gtrsim\frac{\varepsilon}{\varepsilon^2+t^2}$ for the last two phases, we can summarise our bounds as
\begin{equation}\label{eq:phase_theta}
\W_\infty(\mu_\varepsilon^\theta,\nu_\varepsilon^\theta)
\lesssim
\begin{cases}
\varepsilon\left(1+\frac{|\tilde\theta|}{\varepsilon}\right)^{-d} & \text{for }\Psi_{\rm flat},\\
\varepsilon^2\left(1+\frac{|\theta'|}{\varepsilon}\right)^{-d} & \text{for }\Psi_0,\\
\varepsilon^{\frac{d+2}{2}} & \text{for }\Psi_1.
\end{cases}
\end{equation}

\medskip\noindent\textbf{Step 5: Integration over directions.}
On $|\theta_d|\le\frac{1}{4}$, Step 3 gives $\W_\infty(\mu_\varepsilon^\theta,\nu_\varepsilon^\theta)\lesssim\varepsilon^{d+3}$, which suffices for all three claims. On $|\theta_d|>\frac{1}{4}$, we may use $\tilde\theta=(\theta_1,\theta')$ as coordinates on each hemisphere. For the flat phase, using \eqref{eq:phase_theta} and substituting $\tilde\theta=\varepsilon y$ gives
\[
 \int_{|\theta_d|>\frac{1}{4}}\W_\infty(\mu_\varepsilon^\theta,\nu_\varepsilon^\theta)^p\,\dd\sigma(\theta)
 \lesssim \varepsilon^{p+d-1}\int_{\mathbb R^{d-1}}(1+|y|)^{-dp}\,\dd y
 \lesssim \varepsilon^{p+d-1},
\]
since $dp>d-1$. Taking the $p$-th root proves (i).

For $\Psi_0$, only the $d-2$ coordinates $\theta'$ occur in~\eqref{eq:phase_theta}. Integration in $\theta_1\in[-1,1]$ costs at most a factor of two. Rescaling $\theta'=\varepsilon y$ as above gives $O(\varepsilon^{2p+d-2})$ for the integral of the $p$-th power, hence (ii). Finally, the estimate for $\Psi_1$ in~\eqref{eq:phase_theta} is uniform in the direction, proving (iii).
\end{proof}

\subsection{Atomic mass}\label{sec:circle_atom}

The following simple construction gives the remaining bound $\kappa\le\frac{1}{p}$ in both comparisons with $\W_p$. In $\mathbb{R}^d$, let $\omega$ be the uniform probability measure on the unit circle of $\Span(e_1,e_2)$ and, for $0 < \varepsilon \le \frac{1}{2}$, set
\[
\mu_{\varepsilon} := (1 - \varepsilon) \omega + \varepsilon \delta_0 .
\]

\begin{figure}[htbp]
\centering
\begin{tikzpicture}[font=\small]
\begin{scope}
  \draw[teal!75!black,thick] (0,0) circle (1.12);
  \foreach \angle in {25,145,265}
    \draw[->,black!55] (\angle:.13)--(\angle:1.09);
  \fill (0,0) circle (2pt);
  \node[below right] at (0,0) {$\varepsilon$};
  \node at (0,1.47) {Transport in the plane};
\end{scope}
\begin{scope}[xshift=4.8cm,x=1.65cm,y=2.2cm,yshift=-.50cm]
  \node at (0,1.17) {CDFs after projection onto $\theta$};
  \draw[->,black!55] (-1.09,0)--(1.15,0) node[right] {$t$};
  \foreach \t in {-1,0,1} \node[below] at (\t,0) {$\t$};
  \draw[teal!75!black,thick] plot[domain=0:1,samples=65] ({-cos(180*\x)},\x);
  \draw[densely dashed,thick] plot[domain=0:.5,samples=35] ({-cos(180*\x)},{.75*\x});
  \draw[densely dashed,thick] plot[domain=.5:1,samples=35] ({-cos(180*\x)},{.75*\x+.25});
  \draw[fill=white] (0,.375) circle (1.4pt);
  \fill (0,.625) circle (1.4pt);
\end{scope}
\end{tikzpicture}
\caption{The direction $\theta$ is an arbitrary direction in the plane supporting the circle.}
\label{fig:sharpness_atom}
\end{figure}
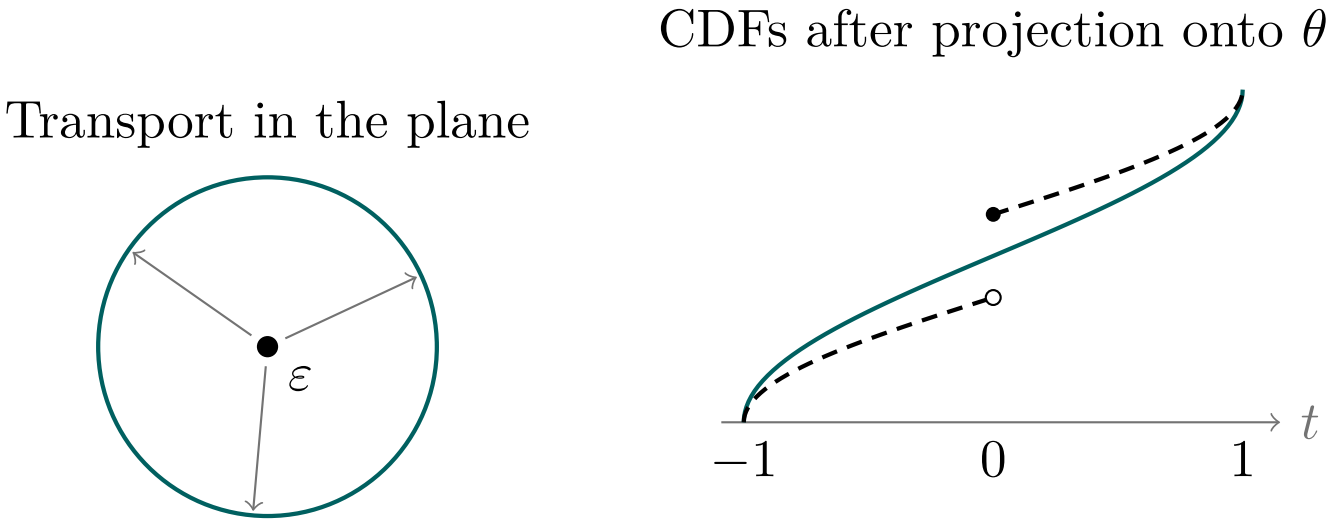

Figure~\ref{fig:sharpness_atom} illustrates the construction. The CDF of $\mu_\varepsilon^{\theta}$ (dashed) remains at distance at most $\frac{\varepsilon}{2}$ from that of $\omega^{\theta}$ (solid).

\begin{proposition}\label{prop:circle_atom}
For all $0<\varepsilon\le\frac12$ and $1 \le p < \infty$,
\[
\W_p(\mu_{\varepsilon},\omega) = \varepsilon^{\frac{1}{p}},
\qquad
\SW_p(\mu_{\varepsilon},\omega) \le \MSW_p(\mu_{\varepsilon},\omega) \le \MSW_\infty(\mu_\varepsilon,\omega) \le \pi\varepsilon .
\]
In particular, letting $\varepsilon\to0$, if $\W_p\lesssim\SW_p^{\kappa}$ or $\W_p\lesssim\MSW_p^{\kappa}$ for all probability measures supported in $B_1$, then $\kappa\le\frac1p$.
\end{proposition}

\begin{proof}
Every $y\in\supp(\omega)$ satisfies $|0-y|=1$. For $1\le p<\infty$ and every coupling $\pi\in\mathcal C(\mu_\varepsilon,\omega)$,
\[
\int_{\mathbb R^d\times\mathbb R^d}|x-y|^p\,\dd\pi(x,y)
\ge\int_{\{0\}\times\supp(\omega)}|0-y|^p\,\dd\pi(x,y)
=\mu_\varepsilon(\{0\})
=\varepsilon,
\]
while keeping $(1-\varepsilon)\omega$ fixed and sending the atom $\varepsilon\delta_0$ to $\varepsilon\omega$ achieves equality, so $\W_p(\mu_\varepsilon,\omega)=\varepsilon^{\frac{1}{p}}$.

For the sliced distances, fix $\theta\in\mathbb S^{d-1}$ and let $r:=(\theta_1^2+\theta_2^2)^{\frac{1}{2}}$. If $r=0$, then $\mu_\varepsilon^\theta=\omega^\theta=\delta_0$. Otherwise, by rotational invariance of $\omega$, the projection $\omega^\theta$ has density $\frac{1}{\pi\sqrt{r^2-t^2}}\mathbf 1_{(-r,r)}(t)\ge\frac{1}{\pi r}\mathbf 1_{(-r,r)}(t)$. Thus both $\mu_\varepsilon^\theta$ and $\omega^\theta$ dominate $b^\theta(t)\,\dd t:=\frac{1-\varepsilon}{\pi r}\mathbf 1_{(-r,r)}(t)\,\dd t$. Meanwhile, the CDF difference $F_{\mu_\varepsilon^\theta}-F_{\omega^\theta}=\varepsilon(\mathbf 1_{[0,\infty)}-F_{\omega^\theta})$ vanishes outside $(-r,r)$ and satisfies $|\mathbf 1_{[0,\infty)}-F_{\omega^\theta}|\le\frac12$ on $(-r,r)$ since $F_{\omega^\theta}(0)=\frac12$ by symmetry. Using $r\le1$ and $\varepsilon\le\frac12$, we obtain
\[
|F_{\mu_\varepsilon^\theta}(t)-F_{\omega^\theta}(t)|
\le \frac{\varepsilon}{2}\,\mathbf 1_{(-r,r)}(t)
= \frac{\pi r\varepsilon}{2(1-\varepsilon)}\,b^\theta(t)
\le \pi\varepsilon\,b^\theta(t),
\]
and Lemma~\ref{lemma:winf_background} yields $\W_\infty(\mu_\varepsilon^\theta,\omega^\theta)\le \pi\varepsilon$. Taking the supremum over $\theta$ gives \[\MSW_\infty(\mu_\varepsilon,\omega)\le\pi\varepsilon,\]
from which all remaining claims follow.
\end{proof}

\begin{remark}\label{rem:radon_shadow}
Proposition~\ref{prop:circle_atom} exploits a phenomenon specific to dimensions $d\ge2$: the generic projection of a hollow set, here $\mathbb S^1$, fills its interior with a strictly positive density. As a result, an atom of mass $\varepsilon$ at $0$ is topologically isolated in the support (costing $\varepsilon^{\frac{1}{p}}$ in $\W_p$, and $1$ in $\W_\infty$), yet in every 1D projection it falls inside the support of the projected density, where absorbing mass $\varepsilon$ shifts quantiles by only $O(\varepsilon)$ even in $\W_\infty$.
\end{remark}

\section*{Statements and declarations}

\noindent\textbf{Use of generative AI.} The author made use of large language models for literature searches and manuscript editing. These models also helped draft some of the sharpness constructions, which the author subsequently verified and rewrote. The author wrote all mathematical statements and proofs and takes full responsibility for the article.

\bibliographystyle{alpha}
\bibliography{works_wp}

\end{document}